\documentclass[11pt,a4paper,twoside]{amsart}
\usepackage{amssymb,amsmath,amsthm,graphicx}
\theoremstyle{plain}
\newtheorem{theorem}{Theorem}[section]

\newtheorem{lemma}[theorem]{Lemma}

\theoremstyle{remark}
\newtheorem{remark}[theorem]{Remark}

\usepackage{hyperref}

\numberwithin{equation}{section}
\allowdisplaybreaks

\renewcommand{\Re}{\operatorname{Re}}
\newcommand{\rre}{\mathbb{R}}
\newcommand{\pt}{\partial}

\begin{document}
\title[Remark on scattering for the generalized KdV equation]
{Remark on scattering for the generalized\\
Korteweg-de Vries equation}


\author{Jun-ichi Segata}
\address{Faculty of Mathematics, Kyushu University, 
Fukuoka, 819-0395, Japan}
\email{segata@math.kyushu-u.ac.jp}



\maketitle

\begin{abstract} 
We study the scattering problem of the generalized 
Korteweg-de Vries (gKdV) equation for the small initial data. 
In \cite{HN1}, Hayashi-Naumkin proved the 
scattering in $L^2$ and the large time asymptotics in $L^{\infty}$ 
for small solutions to the gKdV equation when 
the power of the nonlinearity is greater than three 
assuming that the initial data belong to the weighted Sobolev space
$H^{1,1}$. In this paper, we establish a similar scattering result under 
the weaker assumption that the initial data belong to $H^1\cap H^{0,1}$.
\end{abstract}

\section{Introduction}

We study the scattering problem 
for the generalized Korteweg-de Vries 
equation
\begin{eqnarray}
\left\{
\begin{array}{l}
\displaystyle{
\pt_tu-\frac13\pt_x^3u=\mu\pt_x(|u|^{p-1}u),
\qquad t,x\in\rre,}\\
\displaystyle{u(0,x)=u_{0}(x),
\qquad\qquad\qquad\ \ \ \ x\in\rre,}
\end{array}
\right.
\label{gKdV}
\end{eqnarray}
where $u:\rre\times\rre\to\rre$ is an unknown function, 
$u_{0}:\rre\to\rre$ is a given function, 
and $\mu\in\rre\backslash\{0\}$ and $p>1$ 
are constants. 
Equation (\ref{gKdV}) is a generalization of famous 
Korteweg-de Vries equation \cite{KV} 
and the modified Korteweg-de Vries equation \cite{L}.  

In this paper, we focus on the small-data scattering problem for \eqref{gKdV}.
It is known that small solutions to \eqref{gKdV} scatter to solutions of 
the Airy equation as $t\to\infty$ when $p>3$ \cite{CW,HN1,PV,St}, 
whereas scattering fails when $p\le3$ \cite{HN6,R}. 
See also \cite{CCV,DZ,GPR,HN2,HN3,HN4,HN5} for modified scattering 
of the modified KdV equation, i.e., \eqref{gKdV} with $p=3$. 

We note that in those results, the classes of the initial and asymptotic states 
are different. From a physical perspective, however, 
it is natural to require that the initial 
and asymptotic states belong to the same class. In this direction, 
Kenig-Ponce-Vega \cite{KPV} proved small-data scattering for (\ref{gKdV}) 
in the scaling-critical Sobolev space $\dot{H}^{s_p}$ for integer $p\ge 5$, where 
$s_p := 1/2 - 2/(p-1)$ is the scaling-critical exponent 
(see also Strunk \cite{Strunk} for the case of non-integer $p \ge 5$). 
In \cite{MS3}, Masaki and the author proved 
small-data scattering for \eqref{gKdV} in the weighted Sobolev space $H^1 \cap H^{0,1}$ 
for $21/5 < p \le5$ (see \eqref{ss} below for the definition of $H^{0,1}$). 
Tao \cite{T1} proved global well-posedness and small-data scattering 
for (\ref{gKdV}) with the quartic nonlinearity $\mu \partial_x(u^4)$ 
in $\dot{H}^{s_4}$ (see also Koch-Marzuola \cite{KM} 
for the scattering result in $\dot{B}^{s_4}_{\infty,2}$). 
Furthermore, 
Harrop-Griffiths \cite{B} proved modified scattering for  (\ref{gKdV}) with $p=3$ 
in $H^1 \cap H^{0,1}$ with a slight loss of regularity in the asymptotic state. 
So far, no scattering result in this direction is known for 
(\ref{gKdV}) with $3<p \le 21/5$. 

The difficulty in proving scattering of (\ref{gKdV}) for smaller values 
of $p$ stems from the fact that the nonlinearity becomes stronger 
as $p$ decreases. Therefore, proving scattering requires 
a more refined analysis of the interactions of solutions by the nonlinearity. 
For the case $3<p\le21/5$, Hayashi-Naumkin  \cite{HN1} proved 
the scattering in $L^2$ and the large time asymptotics in $L^{\infty}$ 
for small solutions to (\ref{gKdV}) when $p>3$ 
assuming that the initial data belong to the weighted Sobolev space
$H^{1,1}$. In this paper, we establish a similar scattering result under 
the weaker assumption that the initial data belong to $H^1\cap H^{0,1}$.

To state our main result, we introduce several notations. 
For $s\in\rre$, let $H^s=H^s(\rre)$ be the usual Sobolev space. 
For $s,\alpha\in\rre$, we 
define a weighted Sobolev space $H^{s,\alpha}=H^{s,\alpha}(\rre)$ by 
\begin{eqnarray}
	\ \ \ \ \ \ 
	H^{s,\alpha}(\rre):=\left\{f\in L^2(\rre)\ ;\ 
	\|f\|_{H^{s,\alpha}} =\|\langle x\rangle^{\alpha}\langle -i\pt_x\rangle^s f\|_{L^{2}}<\infty\right\},
	\label{ss}
\end{eqnarray}
where $\langle x\rangle=\sqrt{1+x^2}$ and $\langle -i\pt_x\rangle=\sqrt{1-\pt_x^2}$. 
Let $\{U(t)\}_{t\in\rre}$ be an Airy evolution group defined by 
$U(t)={{\mathcal F}}^{-1}e^{-i(1/3)t\xi^3}{{\mathcal F}}$, where 
${{\mathcal F}}$ and ${{\mathcal F}}^{-1}$ are the Fourier transform 
and its inverse transform. Let $Ai$ be the Airy function defined by
\footnote{In this paper, $Ai$ is defined differently from the standard Airy function. 
More precisely, $Ai$ is defined as the function obtained without 
taking the real part of the standard Airy function.} 
\begin{eqnarray}
Ai(x)
=\frac{1}{\pi}
\int_0^{\infty}e^{ix\xi-\frac13i\xi^3}d\xi.
\label{Airy}
\end{eqnarray}

Our main result is as follows.

\begin{theorem}
\label{thm1} 
Let $p>3$. 
Then there exists $\varepsilon_{0}>0$ 
such that if $u_{0}\in H^1(\rre)\cap H^{0,1}(\rre)$ 
satisfies $\varepsilon:=\|u_{0}\|_{H^1}+\|u_0\|_{H^{0,1}}\le\varepsilon_{0}$, 
then there exists a unique global solution 
$u\in C(\rre ; H^1(\rre))$ 
to (\ref{gKdV}) which scatters in $L^2(\rre)$ for positive time direction. 
More precisely, there exists a unique function $u_{+}\in L^2(\rre)$ 
such that 
\begin{eqnarray}
\|u(t)-U(t)u_{+}\|_{L_x^2}\le C\varepsilon^p t^{-\frac{p-3}{3}}
\label{scattering}
\end{eqnarray}
for $t\ge1$. 
Furthermore, 
$\widehat{u}_{+}\in L^{\infty}(\rre)$ and 
\begin{eqnarray}
\lefteqn{\left|u(t,x)-\sqrt{2\pi}t^{-\frac13}
\Re\left[Ai(t^{-\frac13}x)\widehat{u}_{+}(\chi)\right]\right|}
\qquad\qquad\qquad\qquad\qquad
\label{scattering2}\\
&\le&C\varepsilon t^{-\min\{\frac12,\frac{p-2}{3}\}}\left\langle t^{-\frac13}x\right\rangle^{-\frac14},
\nonumber
\end{eqnarray}
for $t\ge1$, where $\chi=\sqrt{x/t}$ for $x\ge0$ and $\chi=0$ for $x\le0$, and 
$Ai$ is the Airy function given by (\ref{Airy}). 
We have a similar result for the negative time direction. 
\end{theorem}

We now give the outline of the proof of Theorem \ref{thm1}. 
One of the key ingredients in the proof of Theorem \ref{thm1} is the derivation 
of a time-decay estimate for solutions $u$ to \eqref{gKdV} in $L^{\infty}$. 
To obtain this estimate, we introduce a new unknown function
\begin{eqnarray}
w(t,\xi):=\mathcal{F}\left[U(-t)u(t,\cdot)\right](\xi)\label{new}
\end{eqnarray}
and prove the global bounds for $w$ : 
\begin{eqnarray}
\sup_{t\ge0}
\left\{\|w(t)\|_{L_{\xi}^{\infty}}+
\langle t\rangle^{\min\{\frac{p}{3}-\frac76,0\}}\|\pt_{\xi}w(t)\|_{L_{\xi}^2}\right\}\le C\varepsilon.
\label{long}
\end{eqnarray}

To obtain an $L^{\infty}$ estimate for $w$, we derive the evolution equation 
for $w$ by using the factorization decomposition of the Airy evolution group $U(t)$ 
introduced by Hayashi-Naumkin \cite{HN4} (See (\ref{f1}) and (\ref{f2}) in Section 2 below). 
In \cite{HN4}, to study the asymptotic behavior of solutions to \eqref{gKdV} with 
$p=3$, they investigated in detail the effects of oscillations in the nonlinear term 
by using the factorization technique. Unfortunately, in our setting, the nonlinear term 
is not a polynomial in $u$, making it difficult to analyze the effects of these 
oscillations in detail. To overcome this difficulty, we employ the Fourier series expansion 
of the nonlinear term, following the approach of Masaki and the author \cite{MS2}. 
Combining these two techniques, we derive the evolution equation for $w$ 
(see \eqref{nl} in Section 2 below). Then, by exploiting the estimates 
for the linear operators appearing in the factorization decomposition 
of the Airy evolution group established in \cite{HN4}, we obtain 
$L^{\infty}$ estimate of $w$. 

Furthermore, we derive an $L^2$ bound of $\pt_{\xi}w$ 
by exploiting the vector field 
\[
J=U(t)xU(-t)=x+t\pt_x^2.
\] 
Since the presence of second derivatives in $J$ prevents us applying 
the standard energy method for \eqref{gKdV}, as in \cite{HN1}, 
we estimate the $L^2$ norm of $Ju$ through the auxiliary function 
\[
v=Ju+3\mu t|u|^{p-1}u. 
\]
Thanks to the correction term $3\mu t|u|^{p-1}u$, 
we are able to apply the standard energy method to the evolution equation for $v$ 
and obtain an $L^2$ estimate for $\pt_{\xi}w$. 

Once the long-time bounds \eqref{long} for $w$ have been established, 
the $L^{\infty}$ decay estimate and the scattering of $u$ follow 
by a standard argument.

\begin{remark}
In view of the modified scattering result obtained by \cite{B} 
for the modified KdV equation, we expect that scattering 
for \eqref{gKdV} holds in $H^1\cap H^{0,1}$ for any $p>3$ 
when the initial data belong to $H^1\cap H^{0,1}$. 
However, as mentioned above, the non-polynomial 
nonlinearity makes it difficult to analyze the interactions 
of solutions by the nonlinear term. We would like to consider this 
problem as a future work. 
\end{remark}

The rest of the paper is organized as follows. 
In Section 2, we derive the evolution equation 
of $w$ defined by (\ref{new}). 
In Section 3, we summarize the estimates 
for the linear operators appearing in the 
factorization decompositions of the Airy evolution 
group obtained in \cite{HN4}. 
In Section 4, we derive the $L^{\infty}$ estimate 
of the time derivative of $w$. Finally, in Section 5, 
we prove Theorem \ref{thm1}.

\section{Derivation of the evolution equation for new unknown function}

In this section, we derive the evolution equation for 
$w$ defined by (\ref{new}). 
Let $u$ be a solution to (\ref{gKdV}). 
Applying ${{\mathcal F}}U(-t)$ to (\ref{gKdV}), we see that $w$ satisfies
\begin{eqnarray}
\pt_tw=\mu p{{\mathcal F}}U(-t)\left[
|u|^{p-1}\partial_x u\right].
\label{w5}
\end{eqnarray}
To analyze the nonlinear term in (\ref{w5}), 
we employ the factorization decomposition 
of the Airy evolution group $U(t)$ 
obtained by Hayashi-Naumkin \cite{HN4} :
\begin{eqnarray}
\lefteqn{[\mathcal{F}U(-t)\phi](\xi)}\ \ \ \label{f1}\\
&=&Q(t)M(t)^{-1}B^{-1}D(t)^{-1}\phi
+R(t)B^{-1}D(t)^{-1}\phi,\nonumber\\ 
\lefteqn{[U(t)\mathcal{F}^{-1}\phi](x)}\ \ \ \label{f2}\\
&=&D(t)B\left(M(t)V(t)\phi+
\overline{M(t)V(t)\phi}\right)+D(t)BW(t)\phi,\nonumber
\end{eqnarray}
where $M(t)$ and $D(t)$ are multiplication and dilation operators 
defined by 
\begin{align*}
[M(t)\phi](x) = e^{\frac23itx^3}\phi(x),\qquad 
[D(t)\phi](x) = |t|^{-\frac12}\phi\left(\frac{x}{t}\right),
\end{align*}
operator $B$ is given by 
\begin{align*}
(B\phi)(x) =\phi(|x|^{-\frac12}x),
\end{align*}
and the linear operators $Q(t)$, $R(t)$, $V(t)$, and $W(t)$ 
are defined by 
\begin{eqnarray*}
[Q(t)\phi](\xi)
&=&\sqrt{\frac{2}{\pi}}t|t|^{-\frac12}
\int_0^{+\infty}e^{itS(x,\xi)}\phi(x)xdx,
\qquad\xi\in\rre,\\        
\ [R(t)\phi](\xi)
&=&-\sqrt{\frac{2}{\pi}}t|t|^{-\frac12}
\int_{-\infty}^0e^{itS_0(x,\xi)}\phi(x)xdx,
\qquad\xi\in\rre,\\ \ 
[V(t)\phi](x)
&=&\frac{|t|^{\frac12}}{\sqrt{2\pi}}{{\bf 1}}_{(0,\infty)}(x)
\int_{-\infty}^{+\infty}e^{-itS(x,\xi)}
\phi(\xi)\chi(x^{-1}\xi)d\xi,\quad x\in\rre,\\ \ 
[W(t)\phi](x)
&=&\frac{|t|^{\frac12}}{\sqrt{2\pi}}{{\bf 1}}_{(-\infty,0]}(x)
\int_{-\infty}^{+\infty}e^{-itS_0(x,\xi)}
\phi(\xi)d\xi,\quad x\in\rre,
\end{eqnarray*}
where  
$\chi\in C^2(\rre)$ satisfies $\chi(\xi)=0$ if $\xi\le-1/3$, 
$\chi(\xi)=1$ if $\xi\ge1/3$, and $\chi(\xi)+\chi(-\xi)\equiv1$, 
$S(x,\xi)=(2/3)x^3-x^2\xi+(1/3)\xi^3$, and $S_0(x,\xi)=x^2\xi+(1/3)\xi^3$.

Applying the factorization decomposition 
(\ref{f1}) of $\mathcal{F}U(-t)$ to the right hand side of (\ref{w5}), 
we have
\begin{eqnarray*}
\pt_tw
&=&
\mu pQ(t)M(t)^{-1}B^{-1}D(t)^{-1}
\Bigl[|u|^{p-1}\partial_x u\Bigr]\\
& &+\mu pR(t)B^{-1}D(t)^{-1}
\Bigl[|u|^{p-1}\partial_x u\Bigr].
\end{eqnarray*}
Furthermore, by the factorization decomposition (\ref{f2}) 
for $U(t)\mathcal{F}^{-1}$, we obtain
\begin{eqnarray*}
\pt_tw&=&\mu pQ(t)M(t)^{-1}B^{-1}D(t)^{-1}\label{jk}\\
& &\qquad
\Bigl[
\bigl|D(t)B(M(t)V(t)w+\overline{M(t)V(t)w})\bigr|^{p-1}
\nonumber\\
& &\qquad\qquad
\times D(t)B(M(t)V(t)i\xi w+\overline{M(t)V(t)i\xi w})
\Bigr]\nonumber\\
& &+\mu pR(t)B^{-1}D(t)^{-1}
\Bigl[
|D(t)BW(t)w|^{p-1}D(t)BW(t)i\xi w
\Bigr]\nonumber\\
&=&
\mu p|t|^{-\frac{p-1}{2}}Q(t)M(t)^{-1}B^{-1}\nonumber\\
& &\qquad
\Bigl[
\bigl|
B(M(t)V(t)w+\overline{M(t)V(t)w})\bigr|^{p-1}
\nonumber\\
& &
\qquad\qquad\times
B\Bigl(M(t)V(t)i\xi w
+\overline{M(t)V(t)i\xi w}
\Bigr)
\Bigr]
\nonumber\\
& &
+\mu p|t|^{-\frac{p-1}{2}}R(t)B^{-1}
\Bigl[
|BW(t)w|^{p-1}BW(t)i\xi w
\Bigr]
\nonumber\\
&=&\mu p|t|^{-\frac{p-1}{2}}Q(t)M(t)^{-1}
\nonumber\\
& &\qquad
\Bigl[
\bigl|M(t)V(t)w+\overline{M(t)V(t)w}\bigr|^{p-1}
\nonumber\\
& &
\qquad\qquad\times
\Bigl(
M(t)V(t)i\xi w
+\overline{M(t)V(t)i\xi w}
\Bigr)\Bigr]
\nonumber\\
& &
+\mu p|t|^{-\frac{p-1}{2}}R(t)
\Bigl[
|W(t)w|^{p-1}W(t)i\xi w
\Bigr].\nonumber
\end{eqnarray*}
To examine the effect of the oscillation factor $M(t)$ 
in the right hand side of the above equations, 
as in \cite{MS2}, we use the Fourier series expansion of the 
nonlinear term 
\[
|u+\overline{u}|^{p-1}
=\sum_{k\in\mathbb Z}
c_{2k}|u|^{p-1-2k}u^{2k},
\]
where $c_n$ is the $n$-th coefficients of the above Fourier series :
\[
c_n=\frac{2^p}{\pi}
\int_0^{\pi}
|\cos\theta|^{p-1}\cos n\theta d\theta.
\]
We note that 
\begin{eqnarray}
\sum_{k\in\mathbb Z}|c_{2k}|<+\infty\label{ad}
\end{eqnarray}
bacause 
$|\cos\theta|^{p-1}\in C^2([0,2\pi])$ for $p>3$ 
(see \cite[Chapter 2, Corollary 2.4]{SS} for instance).
%
Thus, we obtain
\begin{eqnarray*}
\pt_tw&=&\mu p|t|^{-\frac{p-1}{2}}Q(t)M(t)^{-1}\\
& &
\times\sum_{k\in\mathbb Z}
c_{2k}
|M(t)V(t)w|^{p-1-2k}(M(t)V(t)w)^{2k}
M(t)V(t)i\xi w\\
& &+\mu p|t|^{-\frac{p-1}{2}}Q(t)M(t)^{-1}\\
& &
\times\sum_{k\in\mathbb Z}
c_{2k}
|M(t)V(t)w|^{p-1-2k}(M(t)V(t)w)^{2k}
\overline{M(t)V(t)i\xi w}\\
& &
+\mu p|t|^{-\frac{p-1}{2}}
R(t)\left[|W(t)w|^{p-1}W(t)i\xi w\right]\\
&=&
\mu p|t|^{-\frac{p-1}{2}}
\sum_{k\in\mathbb Z}
c_{2k}
Q(t)\left[M(t)^{2k}
|V(t)w|^{p-1-2k}
\bigl(V(t)w\bigr)^{2k}
V(t)i\xi w\right]
\\
& &+\mu p|t|^{-\frac{p-1}{2}}
\sum_{k\in\mathbb Z}
c_{2k}
Q(t)\left[M(t)^{2k-2}
|V(t)w|^{p-1-2k}
\bigl(V(t)w\bigr)^{2k}
\overline{V(t)i\xi w}\right]
\\
& &+\mu p|t|^{-\frac{p-1}{2}}
R(t)\left[|W(t)w|^{p-1}W(t)i\xi w\right].
\end{eqnarray*}
Note that for $\alpha\neq-1$, we have (see \cite[p.56]{HN4})
\[
Q(t)\left[M(t)^{\alpha}\phi\right](\xi)
=
E^{-\frac{\alpha(\alpha+2)}{(\alpha+1)^2}}
\left[Q((\alpha+1)t)\phi\right]\left(\frac{\xi}{\alpha+1}\right),
\]
where $E=E(t,\xi)=e^{-\frac13it\xi^3}$. Hence 
we obtain the evolution equation of $w$ :
\begin{eqnarray}
\label{nl}\\
\pt_tw&=&
\mu p|t|^{-\frac{p-1}{2}}
\sum_{k\in\mathbb Z}
c_{2k}
E^{-\frac{4k(k+1)}{(2k+1)^2}}
\nonumber\\
& &
\quad
\times 
Q((2k+1)t)
\left[|V(t)w|^{p-1-2k}\bigl(V(t)w\bigr)^{2k}V(t)i\xi w\right]
\left(\frac{\xi}{2k+1}\right)
\nonumber\\
& &
+\mu p|t|^{-\frac{p-1}{2}}
\sum_{k\in\mathbb Z}
c_{2k}
E^{-\frac{4k(k-1)}{(2k-1)^2}}
\nonumber\\
& &
\quad
\times 
Q((2k-1)t)
\left[|V(t)w|^{p-1-2k}
\bigl(V(t)w\bigr)^{2k}
\overline{V(t)i\xi w}\right]\left(\frac{\xi}{2k-1}\right)
\nonumber\\
& &+\mu p|t|^{-\frac{p-1}{2}}
R(t)\left[|W(t)w|^{p-1}W(t)i\xi w\right](\xi).
\nonumber
\end{eqnarray}

\section{Linear Estimates}

In this section, we summarize the estimates 
for the linear operators $Q(t)$, $R(t)$, $V(t)$, and $W(t)$ 
appearing in the factorization decompositions 
(\ref{f1}), (\ref{f2}) of the Airy evolution group which are obtained by 
Hayashi-Naumkin \cite{HN4}. Let us recall that 
the linear operators $Q(t)$, $R(t)$, $V(t)$, and $W(t)$ 
are given by 
\begin{eqnarray}
[Q(t)\phi](\xi)
&=&\sqrt{\frac{2}{\pi}}t|t|^{-\frac12}
\int_0^{+\infty}e^{itS(x,\xi)}\phi(x)xdx,
\label{q}\\        
\ [R(t)\phi](\xi)
&=&-\sqrt{\frac{2}{\pi}}t|t|^{-\frac12}
\int_{-\infty}^0e^{itS_0(x,\xi)}\phi(x)xdx,
\label{r}\\ \ 
[V(t)\phi](x)
&=&\frac{|t|^{\frac12}}{\sqrt{2\pi}}{{\bf 1}}_{(0,\infty)}(x)
\int_{-\infty}^{+\infty}e^{-itS(x,\xi)}
\phi(\xi)\chi(x^{-1}\xi)d\xi,
\label{v}\\ \ 
[W(t)\phi](x)
&=&\frac{|t|^{\frac12}}{\sqrt{2\pi}}{{\bf 1}}_{(-\infty,0]}(x)
\int_{-\infty}^{+\infty}e^{-itS_0(x,\xi)}
\phi(\xi)d\xi,
\label{w}
\end{eqnarray}
where  
$\chi\in C^2(\rre)$ satisfies $\chi(\xi)=0$ if $\xi\le-1/3$, 
$\chi(\xi)=1$ if $\xi\ge1/3$, and $\chi(\xi)+\chi(-\xi)\equiv1$, 
$S(x,\xi)=(2/3)x^3-x^2\xi+(1/3)\xi^3$, and $S_0(x,\xi)=x^2\xi+(1/3)\xi^3$.
%
%

For $L^{\infty}$ estimates for $Q(t)$ and $R(t)$, we have 
the following.

\begin{lemma}[Lemma 2.2 in \cite{HN4}]\label{lem:QR} 

Let $Q(t)$ and $R(t)$ be given by (\ref{q}) and (\ref{r}).

\vskip1mm
\noindent
i) (Estimates for $Q(t)$) Let $0\le\beta\le3/4$. Then
\begin{eqnarray}
\lefteqn{\left|
[Q(t)\phi](\xi)\right|}
\label{Q+}\\
&\le&C|\xi|^{\frac12}|\phi(\xi)|+
C\left\langle |t|^{\frac13}\xi\right\rangle^{\beta-\frac34}
\left\|\left\langle |t|^{\frac13}x\right\rangle^{-\beta}
\pt_x(x\phi)\right\|_{L_x^2(0,\infty)}\nonumber
\end{eqnarray}
for $\xi>0$ and $|t|\ge1$, and 
\begin{eqnarray}
\left|
[Q(t)\phi](\xi)\right|
\le C\left\langle |t|^{\frac13}\xi\right\rangle^{\beta-\frac34}
\left\|\left\langle |t|^{\frac13}x\right\rangle^{-\beta}
\pt_x(x\phi)\right\|_{L_x^2(0,\infty)}\label{Q-}
\end{eqnarray}
for $\xi\le0$ and $|t|\ge1$.

\vskip2mm
\noindent
ii) (Estimate for $R(t)$) 
\begin{eqnarray}
\left|
[R(t)\phi](\xi)\right|
\le C
\left\langle |t|^{\frac13}\xi\right\rangle^{-\frac34}
\left(\|\phi\|_{L_x^2(-\infty,0)}+\|x\pt_x\phi\|_{L_x^2(-\infty,0)}\right)
\label{R}
\end{eqnarray}
for $\xi\in\rre$ and $|t|\ge1$.
\end{lemma}

\noindent
\begin{proof}[Proof of Lemma \ref{lem:QR}.] 
See \cite[Lemma 2.2]{HN4} for the case $t\ge1$. 
The case $t\le-1$ follows from the case $t\ge1$ 
and the identities $[Q(t)\phi](\xi)=-\overline{[Q(-t)\overline{\phi}](\xi)}$ 
and $[R(t)\phi](\xi)=-\overline{[R(-t)\overline{\phi}](\xi)}$. 
\end{proof}

\vskip2mm

For $L^{\infty}$ estimates for $V(t)$ and $W(t)$, we have 
the following.

\begin{lemma}[Lemma 2.3 in \cite{HN4}]\label{lem:VW} 
Let $V(t)$ and $W(t)$ be given by (\ref{v}) and (\ref{w}).

\vskip1mm
\noindent
i) (Estimate for $V(t)$) Let $j=0,1$. Then
\begin{eqnarray}
\ \ \ \ \left|
[V(t)\xi^j\phi](x)\right|
\le C|t|^{-\frac{2j-1}{6}}\left\langle |t|^{\frac13}x\right\rangle^{j-\frac12}
\left(\|\phi\|_{L_{\xi}^{\infty}}+|t|^{-\frac16}\|\pt_{\xi}\phi\|_{L_{\xi}^2}\right)
\label{V}
\end{eqnarray}
for $x>0$ and $|t|\ge1$.

\vskip2mm
\noindent
ii) (Estimate for $W(t)$) Let $j=0,1$. Then
\begin{eqnarray}
\ \ \ \ \left|
[W(t)\xi^j\phi](x)\right|
\le C|t|^{-\frac{2j-1}{6}}
\left\langle |t|^{\frac13}x\right\rangle^{j-\frac32}
\left(\|\phi\|_{L_{\xi}^{\infty}}+|t|^{-\frac16}\|\pt_{\xi}\phi\|_{L_{\xi}^2}\right)
\label{W}
\end{eqnarray}
for $x\le0$ and $|t|\ge1$.
\end{lemma}

\noindent
\begin{proof}[Proof of Lemma \ref{lem:VW}.] 
See \cite[Lemma 2.3]{HN4}.
\end{proof}

\vskip2mm

Furthermore, we have the following $L^2$ estimates for 
derivatives of $V(t)$ and $W(t)$.

\begin{lemma}[Lemmas 2.4, 2.5 in \cite{HN4}]\label{lem:dVW} 
Let $V(t)$ and $W(t)$ be given by (\ref{v}) and (\ref{w}).

\vskip1mm
\noindent
i) (Estimate for derivatives of $V(t)$) Let $1/2<\beta<3/2$ and $j=0,1$. Then
\begin{eqnarray}
\label{dV}\\
\left\|\left\langle |t|^{\frac13}x\right\rangle^{-\beta}
x^{1-j}[\pt_xV(t)\xi^j\phi]\right\|_{L_x^2(0,\infty)}
\le C\left(\|\phi\|_{L_{\xi}^{\infty}}+|t|^{-\frac16}\|\pt_{\xi}\phi\|_{L_{\xi}^2}\right)
\nonumber
\end{eqnarray}
for $|t|\ge1$.

\vskip2mm
\noindent
ii) (Estimate for derivatives of $W(t)$) Let $1/2<\beta<3/2$ and $j=0,1$. Then
\begin{eqnarray}
\label{dW}\\
\left\|\left\langle |t|^{\frac13}x\right\rangle^{-\beta}
|x|^{1-j}[\pt_xW(t)\xi^j\phi]\right\|_{L_x^2(-\infty,0)}
\le C\left(\|\phi\|_{L_{\xi}^{\infty}}+|t|^{-\frac16}\|\pt_{\xi}\phi\|_{L_{\xi}^2}\right)
\nonumber
\end{eqnarray}
for $|t|\ge1$.
\end{lemma}

\noindent
\begin{proof}[Proof of Lemma \ref{lem:dVW}.] 
See \cite[Lemma 2.4]{HN4} for i) and 
\cite[Lemma 2.5]{HN4} for ii).
\end{proof}

\begin{lemma}\label{lem:Airy} 
Let $u(t,x)$ be a real-valued function satisfying $Ju\in L^2$ for any $t\ge0$, 
where $J=U(t)xU(-t)=x+t\pt_x^2$. Then we have
\begin{eqnarray*}
\lefteqn{\left|u(t,x)-\sqrt{2\pi}t^{-\frac13}
\Re\left[Ai(t^{-\frac13}x){{\mathcal F}}[U(-t)u](\chi)\right]\right|}\qquad\qquad
\qquad\qquad\qquad\\
&\le&Ct^{-\frac12}\left\langle t^{-\frac13}x\right\rangle^{-\frac14}
\|Ju\|_{L_x^2}
\end{eqnarray*}
for $t>0$, where $\chi=\sqrt{x/t}$ for $x\ge0$ and $\chi=0$ for $x\le0$, 
and $Ai$ is given by (\ref{Airy}).
We have similar asymptotics for the negative time direction.
\end{lemma}

\noindent
\begin{proof}[Proof of Lemma \ref{lem:Airy}.] 
The proof follows from \cite[Lemma 2.1]{HN1} with slight modification.  
See the proof of \cite[Lemma 6]{CCV} for the detail.
\end{proof}

\section{Nonlinear Estimates}

In this section we derive the $L^{\infty}$ estimates 
of the time derivative of $w$ given by (\ref{new}) 
which is needed to prove Theorem \ref{thm1}. 

For $t\in\rre$, we define 
\begin{eqnarray}
\|w\|_{W(t)}:=\|w\|_{L_{\xi}^{\infty}}+
\langle t\rangle^{\min\{\frac{p}{3}-\frac76,0\}}\|\pt_{\xi}w\|_{L_{\xi}^2}.
\label{wwt}
\end{eqnarray}

\begin{lemma}\label{lem:nl} 
Let $w$ be given by (\ref{new}). 
Then, we have
\begin{eqnarray}
|\pt_tw(t,\xi)|
\le C|t|^{-\frac{p}{3}}
\|w\|_{W(t)}^p
\label{nonlinear}
\end{eqnarray}
for $|t|\ge1$ and $\xi\in\rre$.
\end{lemma}

\begin{proof}[Proof of Lemma \ref{lem:nl}.] 
By (\ref{nl}), we have
\begin{eqnarray}
\pt_tw(t,\xi)
=\sum_{k\in\mathbb Z}q_{k,+}(t,\xi)
+\sum_{k\in\mathbb Z}q_{k,-}(t,\xi)
+r(t,\xi),
\label{nl2}
\end{eqnarray}
where 
\begin{eqnarray*}
\lefteqn{q_{k,+}(t,\xi)}\\
&=&
\mu pc_{2k}|t|^{-\frac{p-1}{2}}
E^{-\frac{4k(k+1)}{(2k+1)^2}}
\nonumber\\
& &
\quad
\times 
Q((2k+1)t)
\left[|V(t)w|^{p-1-2k}\bigl(V(t)w\bigr)^{2k}V(t)i\xi w\right]
\left(\frac{\xi}{2k+1}\right),
\nonumber\\
\lefteqn{q_{k,-}(t,\xi)}\\
&=&
\mu pc_{2k}|t|^{-\frac{p-1}{2}}
E^{-\frac{4k(k-1)}{(2k-1)^2}}
\nonumber\\
& &
\quad
\times 
Q((2k-1)t)
\left[|V(t)w|^{p-1-2k}
\bigl(V(t)w\bigr)^{2k}
\overline{V(t)i\xi w}\right]\left(\frac{\xi}{2k-1}\right),
\nonumber
\end{eqnarray*}
and
\begin{eqnarray*}
r(t,\xi)=\mu p|t|^{-\frac{p-1}{2}}
R(t)\left[|W(t)w|^{p-1}W(t)i\xi w\right](\xi).
\end{eqnarray*}
We first evaluate $q_{k,+}$. 
By Lemma \ref{lem:QR} (\ref{Q+}) and (\ref{Q-}) with $\beta=3/4$ 
and a simple inequality 
$|(2k+1)t|\ge |t|$ for any $k\in{{\mathbb Z}}$, we have
\begin{eqnarray*}
\lefteqn{\left|[Q((2k+1)t)\phi]\left(\frac{\xi}{2k+1}\right)\right|}\\
&\le&
C\left|\frac{\xi}{2k+1}\right|^{\frac12}
\left|\phi\left(\frac{\xi}{2k+1}\right)\right|
+
C\left\|
\left\langle (2k+1)^{\frac13}|t|^{\frac13}x \right\rangle^{-\frac34}
\partial_x(x\phi)
\right\|_{L_x^2(0,\infty)}\\
&\le&
C\left|\frac{\xi}{2k+1}\right|^{\frac12}
\left|\phi\left(\frac{\xi}{2k+1}\right)\right|
+C
\left\|\left\langle |t|^{\frac13}x\right\rangle^{-\frac34}\pt_x(x\phi)\right\|_{L_x^2(0,\infty)},
\end{eqnarray*}
where $C$ does not depend on $k$. Hence
\begin{eqnarray*}
\lefteqn{|q_{k,+}(t,\xi)|}\\
&\le&
C|c_{2k}|\,|t|^{-\frac{p-1}{2}}
\left|\frac{\xi}{2k+1}\right|^{\frac12}
\left|[V(t)w]\left(\frac{\xi}{2k+1}\right)\right|^{p-1}
\left|[V(t)i\xi w]\left(\frac{\xi}{2k+1}\right)\right|\\ 
& &+
C|c_{2k}|\,|t|^{-\frac{p-1}{2}}
\Bigl\|
\left\langle |t|^{\frac13}x \right\rangle^{-\frac34}
\partial_x
\Bigl(
x\,|V(t)w|^{p-1-2k}
(V(t)w)^{2k}
V(t)i\xi w
\Bigr)
\Bigr\|_{L_x^2(0,\infty)}
\\
&=:&q_{k,+,1}(t,\xi)
 + q_{k,+,2}(t,\xi).
\end{eqnarray*}
By Lemma \ref{lem:VW} (\ref{V}), 
\begin{eqnarray}
\left|[V(t)w](x)\right|&\le& C |t|^{\frac16}
\left\langle |t|^{\frac13}x\right\rangle^{-\frac12}\|w\|_{W(t)},
\label{e1}\\
\left|[V(t)i\xi w](x)\right|&\le& C|t|^{-\frac16}
\left\langle |t|^{\frac13}x\right\rangle^{\frac12}\|w\|_{W(t)}.
\label{e2}
\end{eqnarray}
Therefore, we see 
\begin{align*}
\left|q_{k,+,1}(t,\xi)\right|
&\le
C|c_{2k}|
|t|^{-\frac{p}{3}+\frac16}
\left|\frac{\xi}{2k+1}\right|^{\frac12}
\left\langle \frac{|t|^{\frac13}\xi}{2k+1}\right\rangle^{-\frac{p-2}{2}}\|w\|_{W(t)}^p
%
\\
&\le
C|c_{2k}|
|t|^{-\frac{p}{3}}
\left\langle \frac{|t|^{\frac13}\xi}{2k+1}\right\rangle^{-\frac{p-3}{2}}\|w\|_{W(t)}^p\\
&\le
C|c_{2k}|
|t|^{-\frac{p}{3}}\|w\|_{W(t)}^p,
\end{align*}
where $C$ is independent of $k$. 

For $q_{k,+,2}$, we have
\begin{eqnarray*}
\left|q_{k,+,2}(t,\xi)\right|
\le C|c_{2k}||t|^{-\frac{p-1}{2}}
(q_{k,+,2}^{(1)}+q_{k,+,2}^{(2)}+q_{k,+,2}^{(3)}),
\end{eqnarray*}
where
\begin{eqnarray*}
q_{k,+,2}^{(1)}
&=&
\left\|\left\langle |t|^{\frac13}x\right\rangle^{-\frac34}
|V(t)w|^{p-1}V(t)i\xi w\right\|_{L_x^2(0,\infty)},\\
q_{k,+,2}^{(2)}
&=&
\left\|\left\langle |t|^{\frac13}x\right\rangle^{-\frac34}x
|V(t)w|^{p-2}\pt_x(V(t)w)V(t)i\xi w\right\|_{L_x^2(0,\infty)},\\
q_{k,+,2}^{(3)}
&=&
\left\|\left\langle |t|^{\frac13}x\right\rangle^{-\frac34}
x|V(t)w|^{p-1}\pt_x(V(t)i\xi w)\right\|_{L_x^2(0,\infty)}.\\
\end{eqnarray*}
By (\ref{e1}) and (\ref{e2}), we. obtain
\begin{align*}
q_{k,+,2}^{(1)}
&\le
C
\left\|
\left\langle |t|^{\frac13}x\right\rangle^{-\frac34}
\left(
|t|^{\frac16}
\left\langle |t|^{\frac13}x\right\rangle^{-\frac12}
\right)^{p-1} |t|^{-\frac16}
\left\langle |t|^{\frac13}x\right\rangle^{\frac12}
\right\|_{L_x^2(0,\infty)}\|w\|_{W(t)}^p
\\
&\le
C|t|^{\frac{p}{6}-\frac13}
\left\|
\left\langle |t|^{\frac13}x\right\rangle^{-\frac{p}{2}+\frac14}
\right\|_{L_x^2(0,\infty)}\|w\|_{W(t)}^p
\\
&\le
C|t|^{\frac{p}{6}-\frac12}
\left\|
\left\langle y\right\rangle^{-\frac{p}{2}+\frac14}
\right\|_{L_y^2(0,\infty)}\|w\|_{W(t)}^p
\\
&\le
C|t|^{\frac{p}{6}-\frac12}\|w\|_{W(t)}^p.
\end{align*}
By Lemma \ref{lem:dVW} (\ref{dV}) 
with $\beta=3/4$, 
we have 
\begin{eqnarray}
\left\|\left\langle |t|^{\frac13}x\right\rangle^{-\frac34}
x\pt_x\left(V(t)w\right)\right\|_{L_x^2(0,\infty)}
&\le&C\|w\|_{W(t)},\label{v3}\\
\left\|\left\langle |t|^{\frac13}x\right\rangle^{-\frac34}
\pt_x\left(V(t)i\xi w\right)\right\|_{L_x^2(0,\infty)}
&\le&C\|w\|_{W(t)}.\label{v4}
\end{eqnarray}
Hence (\ref{e1}), (\ref{e2}), (\ref{v3}) and (\ref{v4}) imply 
\begin{align*}
q_{k,+,2}^{(2)}
&\le
C
\left\|
\left(|t|^{\frac16}\left\langle |t|^{\frac13}x\right\rangle^{-\frac12}\right)^{p-2}
|t|^{-\frac16}
\left\langle |t|^{\frac13}x\right\rangle^{\frac12}
\right\|_{L_x^{\infty}(0,\infty)}\|w\|_{W(t)}^p
\\
&\le
C|t|^{\frac{p}{6}-\frac12}
\left\|\left\langle |t|^{\frac13}x\right\rangle^{-\frac{p}{2}+\frac32}
\right\|_{L_x^{\infty}(0,\infty)}
\|w\|_{W(t)}^p
\\
&\le
C|t|^{\frac{p}{6}-\frac12}\|w\|_W^p,\\
q_{k,+,2}^{(3)}
&\le C\left\|x\left(|t|^{\frac16}\left\langle |t|^{\frac13}
x\right\rangle^{-\frac12}\right)^{p-1}\right\|_{L_x^{\infty}(0,\infty)}
\|w\|_{W(t)}^p
\\
&\le
C|t|^{\frac{p}{6}-\frac12}
\left\||t|^{\frac13}x
\left\langle |t|^{\frac13}x\right\rangle^{-\frac{p}{2}+\frac12}
\right\|_{L_x^{\infty}(0,\infty)}\|w\|_{W(t)}^p
\\
&\le
C|t|^{\frac{p}{6}-\frac12}\|w\|_{W(t)}^p.
\end{align*}
Collecting the above estimates, we obtain 
\[
q_{k,+,2}^{(1)}+q_{k,+,2}^{(2)}+q_{k,+,2}^{(3)}
\le C|t|^{\frac{p}{6}-\frac12}\|w\|_{W(t)}^p.
\]
Therefore
\[
q_{k,+,2}(t,\xi)
\le C|c_{2k}||t|^{-\frac{p}{3}}
\|w\|_{W(t)}^p,
\]
where $C$ is independent of $k$. 
Summing over $k$ and noting (\ref{ad}), we have
\begin{eqnarray}
\sum_{k\in{{\mathbb Z}}}q_{k,+}(t,\xi)
\le C|t|^{-\frac{p}{3}}\|w\|_{W(t)}^p
\sum_{k\in{{\mathbb Z}}}|c_{2k}|
\le C|t|^{-\frac{p}{3}}
\|w\|_{W(t)}^p.\label{q1}
\end{eqnarray}
In a similar way, we have
\begin{eqnarray}
\sum_{k\in{{\mathbb Z}}}q_{k,-}(t,\xi)
\le C|t|^{-\frac{p}{3}}
\|w\|_{W(t)}^p.\label{q2}
\end{eqnarray}
For $r$, Lemma \ref{lem:QR} (\ref{R}) yields
\begin{align*}
r(t,\xi)
&\le C|t|^{-\frac{p-1}{2}}
\left|R(t)\left[|W(t)w|^{p-1}W(t)i\xi w\right](\xi)\right|\\
&\le
C|t|^{-\frac{p-1}{2}}
\left\langle |t|^{\frac13}\xi\right\rangle^{-\frac34}
\Bigl\||W(t)w|^{p-1}W(t)i\xi w\Bigr\|_{L^2_x(-\infty,0)}
\\
&\quad+
C|t|^{-\frac{p-1}{2}}
\left\langle |t|^{\frac13}\xi\right\rangle^{-\frac34}
\Bigl\|
x\partial_x
\Bigl(|W(t)w|^{p-1}W(t)i\xi w\Bigr)
\Bigr\|_{L^2_x(-\infty,0)}
\\
&=: r_1(t,\xi)+r_2(t,\xi).
\end{align*}
By Lemma \ref{lem:VW} (\ref{W}), 
\begin{eqnarray}
\left|[W(t)w](x)\right|&\le&C|t|^{\frac16}
\left\langle |t|^{\frac13}x\right\rangle^{-\frac32}\|w\|_{W(t)},\label{w1}\\
\left|[W(t)i\xi w](x)\right|&\le&C|t|^{-\frac16}
\left\langle |t|^{\frac13}x\right\rangle^{-\frac12}\|w\|_{W(t)}.\label{w2}
\end{eqnarray}
Therefore, we obtain
\begin{eqnarray*}
\lefteqn{r_1(t,\xi)}\\
&\le&
C|t|^{-\frac{p}{2}+\frac12}
\left\langle |t|^{\frac13}\xi\right\rangle^{-\frac34}\\
& &\quad\times\left\|\left(|t|^{\frac16}\left\langle t^{\frac13}
x\right\rangle^{-\frac32}\right)^{p-1}
|t|^{-\frac16}\left\langle |t|^{\frac13}x\right\rangle^{-\frac12}
\right\|_{L_x^2(-\infty,0)}\|w\|_{W(t)}^p\\
&\le&
C|t|^{-\frac{p}{3}+\frac16}
\left\langle |t|^{\frac13}\xi\right\rangle^{-\frac34}
\left\|\left\langle |t|^{\frac13}x\right\rangle^{-\frac32p+1}
\right\|_{L_x^2(-\infty,0)}\|w\|_{W(t)}^p\\
&=&
C|t|^{-\frac{p}{3}}
\left\langle |t|^{\frac13}\xi\right\rangle^{-\frac34}
\left\|\left\langle y\right\rangle^{-\frac32p+1}
\right\|_{L_y^2(-\infty,0)}\|w\|_{W(t)}^p\\
&\le&
C|t|^{-\frac{p}{3}}
\left\langle |t|^{\frac13}\xi\right\rangle^{-\frac34}\|w\|_{W(t)}^p,
\end{eqnarray*}
where we used $-3p+3<0$ in the last inequality. 
For $r_2$, we have
\begin{eqnarray*}
\lefteqn{r_2(t,\xi)}\\
&\le&
C |t|^{-\frac{p-1}{2}}
\left\langle |t|^{\frac13}\xi\right\rangle^{-\frac34}
\left\|
x|W(t)w|^{p-2}
\partial_x(W(t)w)\,
W(t)i\xi w
\right\|_{L_x^2(-\infty,0)}
\\
& &
+C |t|^{-\frac{p-1}{2}}
\left\langle |t|^{\frac13}\xi\right\rangle^{-\frac34}
\left\|
x|W(t)w|^{p-1}
\partial_x(W(t)i\xi w)
\right\|_{L_x^2(-\infty,0)}.
\end{eqnarray*}
By Lemma \ref{lem:dVW} (\ref{dW}) with $\beta=3/4$, 
we have
\begin{eqnarray}
\left\|
\left\langle |t|^{\frac13}x\right\rangle^{-\frac34}
x\partial_x(W(t)w)
\right\|_{L_x^2(-\infty,0)}
\le
C\|w\|_{W(t)},\label{w3}\\
\left\|
\left\langle |t|^{\frac13}x\right\rangle^{-\frac34}
\partial_x(W(t)i\xi w)
\right\|_{L_x^2(-\infty,0)}
\le
C\|w\|_{W(t)}.\label{w4}
\end{eqnarray}
Hence by (\ref{w1}), (\ref{w2}), (\ref{w3}), and (\ref{w4}), 
we obtain
\begin{align*}
\lefteqn{r_2(t,\xi)}\\
&\le
C|t|^{-\frac{p}{2}+\frac12}
\left\langle |t|^{\frac13}\xi\right\rangle^{-\frac34}
\left\|
\left\langle |t|^{\frac13}x\right\rangle^{\frac34}
|W(t)w|^{p-2}
W(t)i\xi w
\right\|_{L_x^\infty(-\infty,0)}\|w\|_{W(t)}
\\
&\quad+
C|t|^{-\frac{p}{2}+\frac16}
\left\langle |t|^{\frac13}\xi\right\rangle^{-\frac34}
\left\|
\left\langle |t|^{\frac13}x\right\rangle^{\frac74}
|W(t)w|^{p-1}
\right\|_{L_x^\infty(-\infty,0)}\|w\|_{W(t)}
\\
&\le
C|t|^{-\frac{p}{2}+\frac12}
\left\langle |t|^{\frac13}\xi\right\rangle^{-\frac34}\\
&\qquad\times
\left\|
\left\langle |t|^{\frac13}x\right\rangle^{\frac34}
\left(|t|^{\frac16}
\left\langle |t|^{\frac13}x\right\rangle^{-\frac32}
\right)^{p-2}
|t|^{-\frac16}\left\langle |t|^{\frac13}x\right\rangle^{-\frac12}
\right\|_{L_x^\infty(-\infty,0)}\|w\|_{W(t)}^p
\\
&\quad+
C|t|^{-\frac{p}{2}+\frac16}
\left\langle |t|^{\frac13}\xi\right\rangle^{-\frac34}
\left\|\left\langle |t|^{\frac13}x\right\rangle^{\frac74}
\left(|t|^{\frac16}
\left\langle |t|^{\frac13}x\right\rangle^{-\frac32}
\right)^{p-1}
\right\|_{L_x^\infty(-\infty,0)}\|w\|_{W(t)}^p
\\
&\le
C|t|^{-\frac p3}
\left\langle |t|^{\frac13}\xi\right\rangle^{-\frac34}
\left\|
\left\langle |t|^{\frac13}x\right\rangle^{-\frac 32p+\frac{13}{4}}
\right\|_{L_x^\infty}\|w\|_{W(t)}^p
\\
&\le
C|t|^{-\frac p3}
\left\langle |t|^{\frac13}\xi\right\rangle^{-\frac34}\|w\|_{W(t)}^p,
\end{align*}
where we used $-(3/2)p+13/4\le0$ in the last inequality. Therefore
\begin{eqnarray}
r(t,\xi)\le 
|t|^{-\frac p3}\left\langle |t|^{\frac13}\xi\right\rangle^{-\frac34}\|w\|_{W(t)}^p.
\label{rr}
\end{eqnarray}
Collecting (\ref{nl2}), (\ref{q1}), (\ref{q2}) and (\ref{rr}), we have 
(\ref{nonlinear}). This completes the proof of Lemma \ref{lem:nl}.
\end{proof}

\section{Proof of Theorem \ref{thm1}}

In this section we prove Theorem \ref{thm1}. 
Henceforth we consider the case $t\ge0$ only since 
the case $t\le0$ can be treated in a similar way.  
We construct the global solution to (\ref{gKdV}) in 
the function space
\begin{eqnarray}
X_T&=&\{u\in C([0,T];H^1) ; \|u\|_{X_T}<\infty\},
\label{Xnorm}\\
\|u\|_{X_T}
&=&\sup_{t\in[0,T]}
\left\{\|{{\mathcal F}}U(-t)u(t)\|_{L_{\xi}^{\infty}}+
\langle t \rangle^{\min\{\frac{p}{3}-\frac76,0\}}\|Ju(t)\|_{L_x^2}\right\},
\nonumber
\end{eqnarray}
where $T\ge0$ and $J=U(t)xU(-t)=x+t\pt_x^2$. 

From the local well-posedness theory for (\ref{gKdV}) by 
Kenig-Ponce-Vega \cite{KPV}, 
we have the following short-time bounds for the solution to (\ref{gKdV}).

\begin{lemma}[Short-time bounds]\label{lem:short}
Let $p\ge3$. Then there exists $\varepsilon_1>0$
such that if $u_0\in H^1(\rre)\cap H^{0,1}(\rre)$ 
satisfies $\varepsilon=\|u_0\|_{H^1}+\|u_0\|_{H^{0,1}}\le\varepsilon_1$, 
then there exists a unique solution $u\in C([0,1]; H^1)$ 
to (\ref{gKdV}) satisfying
\begin{eqnarray}
\|u\|_{X_1}\le C\varepsilon.\label{short}
\end{eqnarray}
\end{lemma}

\begin{proof}[Proof of Lemma \ref{lem:short}] 
By \cite{KPV}, we have that there exists $\varepsilon_1>0$
such that if $u_0\in H^1(\rre)$ 
satisfies $
\|u_0\|_{H^1}\le\varepsilon_1$, 
then there exists a unique solution $u\in C([0,1]; H^1)$ 
to (\ref{gKdV}) satisfying
\begin{eqnarray}
\ \ \ \ \ \ \ \sup_{0\le t\le1}\|u(t)\|_{H_x^1}
+\|\pt_x^2 u\|_{L_x^{\infty}(\rre; L_t^2(0,1))}
+\|u\|_{L_x^{2(p-1)}(\rre; L_t^{\infty}(0,1))}
\le C\varepsilon.
\label{local}
\end{eqnarray}
Next we show (\ref{short}). Since by (\ref{local}), 
\begin{eqnarray}
\|{{\mathcal F}}U(-t)u(t)\|_{L_{\xi}^{\infty}}
&\le&\|U(-t)u(t)\|_{L_x^1}\label{s1}\\
&\le&\|U(-t)u(t)\|_{L_x^2}^{\frac12}\|xU(-t)u(t)\|_{L_x^2}^{\frac12}\nonumber\\
&=&\|u(t)\|_{L_x^2}^{\frac12}\|Ju(t)\|_{L_x^2}^{\frac12}
\le C\varepsilon^{\frac12}\|Ju(t)\|_{L_x^2}^{\frac12},\nonumber
\end{eqnarray}
it suffices to evaluate $L^2$ norm of $Ju$. 
We derive $L^2$ bound of $Ju$ via the auxiliary function
\begin{eqnarray}
v:=Ju+3\mu t|u|^{p-1}u.\label{vp}
\end{eqnarray}
To evaluate $v$, we derive the evolution equation of $v$.
Let $L=\pt_t-(1/3)\pt_x^3$. 
Operating $J$ to the both sides of (\ref{gKdV}) 
and noting $[L,J]=0$, we see
\begin{eqnarray*}
LJu&=&\mu J\pt_x(|u|^{p-1}u).
\end{eqnarray*}
Let 
\begin{eqnarray*}
P:=x\pt_x+3t\pt_t.
\end{eqnarray*}
Then we have 
\begin{eqnarray}
J\pt_x=P-3tL.\label{J1}
\end{eqnarray}
Hence, we easily see 
\begin{eqnarray}
LJu&=&\mu P(|u|^{p-1}u)-3\mu tL(|u|^{p-1}u)
\label{L1}
\\
&=&\mu p|u|^{p-1}Pu-3\mu tL(|u|^{p-1}u).\nonumber
\end{eqnarray}
By (\ref{J1}) and $[J,\pt_x]=-1$, we have 
\begin{eqnarray}
Pu&=&J\pt_xu+3tLu=\pt_xJu-u+3\mu t\pt_x(|u|^{p-1}u)
\label{L2}\\
&=&\pt_xv-u.\nonumber
\end{eqnarray}
Furthermore, since $[L,t]=1$, we have
\begin{eqnarray}
tL(|u|^{p-1}u)=Lt(|u|^{p-1}u)-|u|^{p-1}u.
\label{L3}
\end{eqnarray}
Substituting (\ref{L2}) and (\ref{L3}) into (\ref{L1}), 
we see that $v$ satisfies 
\begin{eqnarray}
Lv=\mu p|u|^{p-1}\pt_xv
-(p-3)\mu|u|^{p-1}u.
\label{gKdV2}
\end{eqnarray}
Hence we have
\[
v(t)=U(t)v(0)+\mu\int_0^tU(t-\tau)
\{p|u|^{p-1}\pt_xv-(p-3)|u|^{p-1}u\}d\tau.
\]
By the local smoothing effect of the Airy evolution group $U(t)$ 
(see \cite[Theorem 3.5]{KPV}), we have
\begin{eqnarray*}
\lefteqn{\sup_{0\le t\le1}\|v(t)\|_{L_x^2}
+\|\pt_x v\|_{L_x^{\infty}(\rre; L_t^2(0,1))}}\ \ \ \\
&\le&
C\varepsilon+C\int_0^1
\||u|^{p-1}\pt_xv\|_{L_x^2}d\tau+C\int_0^1\|u\|_{L_x^{2p}}^pd\tau\\
&=:&C\varepsilon+I_1+I_2,
\end{eqnarray*}
where we recall $\varepsilon=\|u_0\|_{H^1}+\|u_0\|_{H^{0,1}}$. 
By the Cauchy-Schwarz inequality in $t$ and (\ref{local}),
\begin{eqnarray*}
I_1&\le&\||u|^{p-1}\pt_xv\|_{L_t^2((0,1);L_x^2(\rre))}\\
&=&\||u|^{p-1}\pt_xv\|_{L_x^2(\rre;L_t^2(0,1))}\\
&\le&\|u\|_{L_x^{2(p-1)}(\rre;L_t^{\infty}(0,1))}^{p-1}
\|\pt_xv\|_{L_x^{\infty}(\rre;L_t^2(0,1))}\\
&\le&C\varepsilon^{p-1}\|\pt_xv\|_{L_x^{\infty}(\rre;L_t^2(0,1))}.
\end{eqnarray*}
By the Sobolev embedding  $H^1(\rre)\hookrightarrow L^{2p}(\rre)$ 
and (\ref{local}),
\begin{eqnarray*}
I_2\le C\int_0^1\|u(\tau)\|_{H_x^1}^pd\tau
\le C\sup_{0\le t\le1}\|u(t)\|_{H_x^1}^p\le C\varepsilon^p.
\end{eqnarray*}
Collecting the above inequalities
\begin{eqnarray*}
\lefteqn{\sup_{0\le t\le1}\|v(t)\|_{L_x^2}
+\|\pt_x v\|_{L_x^{\infty}(\rre; L_t^2(0,1))}}\ \ \ \\
&\le&C\varepsilon+C\varepsilon^{p-1}\|\pt_xv\|_{L_x^{\infty}(\rre;L_t^2(0,1))}+C\varepsilon^p.
\end{eqnarray*}
By choosing $\varepsilon_1$ even smaller 
so that $C\varepsilon_1^{p-1}\le1/2$ is satisfied, we see
\[
\sup_{0\le t\le1}\|v(t)\|_{L_x^2}
+\|\pt_x v\|_{L_x^{\infty}(\rre; L_t^2(0,1))}
\le C\varepsilon.
\]
Combing the above inequality with (\ref{local}) and (\ref{vp}), 
we obtain
\begin{eqnarray}
\label{s2}\|Ju\|_{L_x^2}&\le& \|v\|_{L_x^2}+Ct\|u\|_{L_x^{2p}}^p\\
&\le& \|v\|_{L_x^2}+C\|u\|_{H_x^1}^p\le C\varepsilon
\nonumber
\end{eqnarray}
for any $0\le t\le1$. By (\ref{s1}) and (\ref{s2}), we have (\ref{short}). 
This completes the proof of Lemma \ref{lem:short}.
\end{proof}

\vskip2mm

Next, we derive the long-time bounds for the solution to (\ref{gKdV}).

\begin{lemma}[Long-time bounds]\label{lem:long}
Let $p>3$. Then there exists $\varepsilon_2>0$
such that if $u_0\in H^1(\rre)\cap H^{0,1}(\rre)$ 
satisfies $\varepsilon=\|u_0\|_{H^1}+\|u_0\|_{H^{0,1}}\le\varepsilon_2$, 
then there exists a unique global solution $u\in C(\rre; H^1)$ 
to (\ref{gKdV}) which satisfies 
\begin{eqnarray}
\|u\|_{X_{\infty}}\le C\varepsilon,\label{global}
\end{eqnarray}
where $\|\cdot\|_{X_{\infty}}$ is given by (\ref{Xnorm}). 
Furthermore, we have
\begin{eqnarray}
|\pt_x^ju(t,x)|&\le&C\varepsilon 
t^{-\frac13-\frac{j}{3}}
\left\langle xt^{-\frac13}\right\rangle^{\frac{j}{2}-\frac14},
\label{uuu1}\\
|u(t,x)\pt_xu(t,x)|&\le&C\varepsilon^2 t^{-1},
\label{uuu2}\\
\|u(t)\|_{L_x^q}&\le&C\varepsilon 
t^{-\frac13(1-\frac1q)}\label{uuu3}
\end{eqnarray}
for any $t\ge1$, where $4<q\le\infty$. 
\end{lemma}

\begin{proof}[Proof of Lemma \ref{lem:long}]
We assume that $u\in X_T$ and let $w(t,\xi)={{\mathcal F}}[U(-t)u](t,\xi)$. 
We note that 
\[
\|u\|_{X_T}
=\sup_{t\in[0,T]}\|w\|_{W(t)},
\]
where 
$W(t)$ is defined by (\ref{wwt}). 

We first evaluate $\pt_x^ju$ in $L^{\infty}$ for $j=0,1$. 
By (\ref{f2}) and Lemma \ref{lem:VW} (\ref{V}), for $x>0$, 
\begin{eqnarray*}
|\pt_x^ju(t,x)|
&=&\left|U(t){{\mathcal F}}^{-1}\left[(i\xi)^j w\right]\right|\\
&=&
\left|D(t)B[M(t)V(t)\left((i\xi)^j w\right)+\overline{M(t)V(t)\left((i\xi)^j w\right)}]\right|\\
&\le&C
t^{-\frac13-\frac{j}{3}}
\left\langle xt^{-\frac13}\right\rangle^{\frac{j}{2}-\frac14}
\|u\|_{X_T}.
\end{eqnarray*}
Furthermore, by (\ref{f2}) and Lemma \ref{lem:VW} (\ref{W}), 
for $x\le0$,
\begin{eqnarray*}
|\pt_x^ju(t,x)|
&=&
\left|D(t)BW(t)\left((i\xi)^j w\right)\right|\\
&\le&Ct^{-\frac13-\frac{j}{3}}
\left\langle xt^{-\frac13}\right\rangle^{\frac{j}{2}-\frac34}\|u\|_{X_T}.
\end{eqnarray*}
Therefore, for any $1\le t\le T$ and $x\in\rre$,
\begin{eqnarray}
|\pt_x^ju(t,x)|&\le&C
t^{-\frac13-\frac{j}{3}}
\left\langle xt^{-\frac13}\right\rangle^{\frac{j}{2}-\frac14}\|u\|_{X_T},
\label{uu1}\\
|u(t,x)\pt_xu(t,x)|&\le&C
t^{-1}\|u\|_{X_T}^2.\label{uu2}
\end{eqnarray}
Furthermore, by (\ref{uu1}),
\begin{eqnarray}
\|u(t)\|_{L_x^q}
&\le&C
t^{-\frac13}\left\|\langle xt^{-\frac13}\rangle^{-\frac14}\right\|_{L_x^q}\|u\|_{X_T}
\label{uu3}\\
&\le&C
t^{-\frac13(1-\frac1q)}\left\|\langle y\rangle^{-\frac14}\right\|_{L_y^q}\|u\|_{X_T}
\nonumber\\
&\le&C
t^{-\frac13(1-\frac1q)}\|u\|_{X_T}\nonumber
\end{eqnarray}
for $4<q\le\infty$.

Next we evaluate $Ju$ in $L^2$. 
We use the function $v$ defined by (\ref{vp}). 
Applying the standard energy method to (\ref{gKdV2}), 
we obtain 
\begin{eqnarray*}
\frac{d}{dt}\|v(t)\|_{L_x^2}^2
&\le&C\|\pt_x(|u|^{p-1})\|_{L_x^{\infty}}\|v(t)\|_{L_x^2}^2
+\|u(t)\|_{L_x^{2p}}^p\|v(t)\|_{L_x^2}\\
&\le&C\|u(t)\|_{L_x^{\infty}}^{p-3}\|u\pt_xu(t)\|_{L_x^{\infty}}\|v(t)\|_{L_x^2}^2
+\|u(t)\|_{L_x^{2p}}^p\|v(t)\|_{L_x^2}
\end{eqnarray*}
for $1\le t\le T$. By (\ref{uu2}) and (\ref{uu3}), 
\begin{eqnarray*}
\frac{d}{dt}\|v(t)\|_{L_x^2}
\le C
t^{-\frac{p}{3}}\|u\|_{X_T}^{p-1}\|v(t)\|_{L_x^2}
+t^{-\frac{p}{3}+\frac16}\|u\|_{X_T}^{p}.
\end{eqnarray*}
Therefore, the Gronwall inequality yields 
\begin{eqnarray}
\|v(t)\|_{L_x^2}\le C\varepsilon+Ct^{\max\{-\frac{p}{3}+\frac76,0\}}\|u\|_{X_T}^{p},
\label{j1}
\end{eqnarray}
where we recall $\varepsilon=\|u_0\|_{H^1}+\|u_0\|_{H^{0,1}}$. 
Hence by (\ref{uu3}) and (\ref{j1}), we have
\begin{eqnarray}
\|Ju(t)\|_{L_x^2}
&\le&\|v(t)\|_{L_x^2}+Ct\|u(t)\|_{L_x^{2p}}^p
\label{jc1}\\
&\le&C\varepsilon+Ct^{\max\{-\frac{p}{3}+\frac76,0\}}\|u\|_{X_T}^{p}
\nonumber
\end{eqnarray}
for any $1\le t\le T$. 

Finally, we derive the $L_{\xi}^{\infty}$ estimate of $w=\mathcal{F}U(-t)u$. 
By Lemma \ref{lem:nl}, we have
\[
|\pt_tw|\le  Ct^{-\frac{p}{3}}\|u\|_{X_T}^{p}.
\]
Integrating the above inequality in time variable on $[1,t]$, 
we obtain
\begin{eqnarray}
\|\mathcal{F}U(-t)u\|_{L_{\xi}^{\infty}}
=\|w\|_{L_{\xi}^{\infty}}\le C\varepsilon+C\|u\|_{X_T}^{p}.
\label{jc2}
\end{eqnarray}
From (\ref{jc1}) and (\ref{jc2}), we see 
\begin{eqnarray*}
\|u\|_{X_T}\le C\varepsilon+C\|u\|_{X_T}^{p}.
\end{eqnarray*}
Hence by the short-time bounds of solution (Lemma \ref{lem:short}) 
and the continuity of $\|\cdot\|_{X_T}$ in $T$, 
we see that if $\varepsilon$ is sufficiently small, then 
$T=\infty$ and we have (\ref{global}). 
Therefore by (\ref{uu1}), (\ref{uu2}) and (\ref{uu3}), 
we have (\ref{uuu1}), (\ref{uuu2}) and (\ref{uuu3}), respectively. 
This completes the proof of Lemma \ref{lem:long}. 
\end{proof}

\begin{proof}[Proof of Theorem \ref{thm1},] 
Let $\varepsilon_0:=\varepsilon_2$ where $\varepsilon_2$ 
is given in Lemma \ref{lem:long}. Then by Lemma \ref{lem:long}, 
we see that if $\varepsilon=\|u_{0}\|_{H^1}+\|u_0\|_{H^{0,1}}
\le\varepsilon_{0}$, then there exists a unique global solution 
$u\in C(\rre; H^1)$ to (\ref{gKdV}) 
which satisfies (\ref{uuu1}), (\ref{uuu2}) and (\ref{uuu3}). 

Next we prove the scattering (\ref{scattering}). 
By (\ref{gKdV}), for $1\le s<t$, we have
\[
U(-t)u(t)-U(-s)u(s)
=\mu\int_s^tU(-\tau)
\pt_x(|u|^{p-1}u)(\tau)d\tau.
\]
Hence by (\ref{uuu2}), 
\begin{eqnarray*}
\lefteqn{\|U(-t)u(t)-U(-s)u(s)\|_{L_x^2}}\\
&\le&
C\int_s^t\|\pt_x(|u|^{p-1}u)(\tau)\|_{L_x^2}d\tau\\
&\le&
C\int_s^t
\|u\pt_xu(\tau)\|_{L_x^{\infty}}\|u(\tau)\|_{L_x^{2(p-2)}}^{p-2}d\tau\\
&\le&
C\varepsilon^2\int_s^t
\tau^{-1}\|u(\tau)\|_{L_x^{2(p-2)}}^{p-2}d\tau.
\end{eqnarray*}
By (\ref{uuu1}) and the conservation of $L^2$ norm of 
solution to (\ref{gKdV}), 
we have
\begin{eqnarray*}
\|u(\tau)\|_{L_x^{2(p-2)}}^{p-2}
&\le&\|u(\tau)\|_{L_x^{2}}\|u(\tau)\|_{L_x^{\infty}}^{p-3}\\
&=&\|u_0\|_{L_x^{2}}\|u(\tau)\|_{L_x^{\infty}}^{p-3}
\le C\varepsilon^{p-2}\tau^{-\frac{p-3}{3}}.
\end{eqnarray*}
Combining the above inequalities, we obtain
\begin{eqnarray*}
\|U(-t)u(t)-U(-s)u(s)\|_{L_x^2}
&\le&
C\varepsilon^p\int_s^t\tau^{-\frac{p}{3}}d\tau\\
&\le&
C\varepsilon^ps^{-\frac{p-3}{3}}\to0\qquad\text{as}\ s\to\infty.
\end{eqnarray*}
Therefore we see that $\{U(-t)u(t)\}_{t\in\rre}$ is a Cauchy sequence 
in $L^2$ as $t\to+\infty$. Hence there exists a function $u_+\in L^2(\rre)$ 
such that (\ref{scattering}) holds. 

Finally we prove the asymptotics (\ref{scattering2}) of the solution. 
By Lemma \ref{lem:Airy} and Lemma \ref{lem:long} (\ref{global}), we see
\begin{eqnarray}
\lefteqn{\left|u(t,x)-\sqrt{2\pi}t^{-\frac13}
\Re\left[Ai(t^{-\frac13}x)w(t,\chi)\right]\right|}\qquad\qquad
\qquad\qquad\label{uinfty1}\\
&\le&C\varepsilon t^{-\min\{\frac12,\frac{p-2}{3}\}}
\left\langle t^{-\frac13}x\right\rangle^{-\frac14},
\nonumber
\end{eqnarray}
where $w=\mathcal{F}[U(-t)u]$. 
Furthermore, by Lemma \ref{lem:nl}, we see that 
there exists $w_+\in L_{\xi}^{\infty}(\rre)$ such that  
\begin{eqnarray}
\|w(t)-w_+\|_{L_{\xi}^{\infty}}\le C\varepsilon^p t^{-\frac{p-3}{3}} 
\label{uinfty}
\end{eqnarray}
for $t\ge1$. Combining (\ref{uinfty1}), (\ref{uinfty}) and 
the elementary property of the Airy function $|Ai(x)|\le C\langle x\rangle^{-1/4}$, 
we obtain
\begin{eqnarray*}
\lefteqn{\left|u(t,x)-\sqrt{2\pi}t^{-\frac13}
\Re\left[Ai(t^{-\frac13}x)w_+(\chi)\right]\right|}\\
&\le&
\left|u(t,x)-\sqrt{2\pi}t^{-\frac13}
\Re\left[Ai(t^{-\frac13}x)w(t,\chi)\right]\right|\\
& &
+\sqrt{2\pi}t^{-\frac13}
|Ai(t^{-\frac13}x)|\|w(t)-w_+\|_{L_{\xi}^{\infty}}\\
&\le&
C\varepsilon t^{-\min\{\frac12,\frac{p-2}{3}\}}
\left\langle t^{-\frac13}x\right\rangle^{-\frac14}.
\end{eqnarray*}
Comparing (\ref{scattering}) and (\ref{uinfty}), 
we see that $w_+=\widehat{u}_+$ a.e.. 
Hence we have (\ref{scattering2}). 
This completes the proof of Theorem \ref{thm1}. 
\end{proof}

\subsection*{Acknowledgements} 
J.S. was supported by JSPS KAKENHI Grant Number 
JP25H00597.  

%


\end{document}